\documentclass[a4paper,reqno]{amsart}

\usepackage{amsmath,amssymb,amsthm,mathrsfs,enumerate}
\usepackage[final]{graphicx}
\setkeys{Gin}{draft=false}
\usepackage{epsfig}
\graphicspath{{./}}
\usepackage{amsfonts}
\usepackage{amssymb}
\usepackage{color}
\usepackage{xcolor}
\usepackage[nospace]{cite}

\usepackage[colorlinks=true]{hyperref}
\hypersetup{linkcolor=violet,urlcolor=cyan,citecolor=cyan,hypertexnames=false}

\usepackage{mathtools}

\usepackage{booktabs}
\usepackage{placeins}

\usepackage{mathtools}

\usepackage{comment}

\usepackage[margin=3cm]{geometry}

\newtheorem{theo}{Theorem}[section]
\newtheorem{lemm}[theo]{Lemma}
\newtheorem{defi}[theo]{Definition}

\newtheorem{rema}[theo]{Remark}
\numberwithin{equation}{section}

\allowdisplaybreaks 

\ifdefined\ShowChanges
  
  \newenvironment{viscblock}{\begingroup\color{blue}}{\endgroup}
\else
  
  \newenvironment{viscblock}{\begingroup\color{black}}{\endgroup}
\fi

\usepackage{caption}
\usepackage{etoolbox}
\makeatletter
\patchcmd{\section}
  {.7\linespacing\@plus\linespacing}
  {1.3\linespacing\@plus\linespacing}
  {}{}
\makeatother
\ifdefined\ShowChanges
  \DeclareCaptionFont{viscosityblue}{\color{blue}}
  \AtBeginEnvironment{table}{\color{blue}}
\else
  \DeclareCaptionFont{viscosityblack}{\color{black}}
  \AtBeginEnvironment{table}{\color{black}}
\fi
\begin{document}
\title{Global regularity for the inviscid Oldroyd-B model in critical Besov spaces}
\author[Y. Lu]{Yi Lu}
\address{Yi Lu: School of Science, Shenzhen Campus of Sun Yat-sen University, Shenzhen 518107, China}
\email{luyi76@mail2.sysu.edu.cn}
\author[C. Liang]{Chen Liang}
\address{Chen Liang: School of Science, Shenzhen Campus of Sun Yat-sen University, Shenzhen 518107, China}
\email{liangch89@mail2.sysu.edu.cn}
\author[Z. Yin]{Zhaoyang Yin}
\address{Zhaoyang Yin: School of Science, Shenzhen Campus of Sun Yat-sen University, Shenzhen 518107, China}
\email{mcsyzy@mail.sysu.edu.cn}
\hypersetup{pdfauthor={Chen Liang, Yi Lu, and Zhaoyang Yin}}
\begin{abstract}
We investigate the inviscid Oldroyd--B system with stress diffusion
$(-\Delta)^\beta\tau$ in $\mathbb{R}^d$,~$d=2,3$. For
$\frac12<\beta\leq1$ and $a\in[0,1]$, we establish global regularity for small initial data in critical Besov spaces. The global energy estimate exploits the distinct behavior of \(u\) at low and high frequencies. Uniqueness then follows from a new cross term in the \(L^2\) difference energy. Our result extends the works of Wu-Zhao \cite{WuZhao2022} and Cheng-Luo-Yang-Yuan \cite{chengluoyangyuan}.
\end{abstract}
\maketitle
\section{Introduction}
The Oldroyd-B model was first introduced systematically by Oldroyd in the 1950s \cite{Oldroyd1950,Oldroyd1958} to describe constitutive models for viscoelastic fluids with respect to material frame indifference. To be more specific, in this paper, we consider the Oldroyd-B model as follows:
\begin{align}\label{general-eq}
\left\{\begin{array}{l}
\partial_tu+u\cdot\nabla u+\nabla P ={\rm div}~\tau+\nu\Delta u,~~~~{\rm div}~u=0,\\[1ex]
\partial_t\tau+u\cdot\nabla\tau+a\tau+Q(\nabla u,\tau)=\alpha D(u)+\mu\Delta\tau,\\[1ex]
u|_{t=0}=u_0,~~\tau|_{t=0}=\tau_0. \\[1ex]
\end{array}\right.
\end{align}
We shall assume that the fluid domain is the entire space $\mathbb{R}^{d}$ for $d=2,3$. In (\ref{general-eq}), $u(t,x)$ denotes the velocity of the polymeric liquid, $\tau(t,x)$ represents the symmetric stress tensor and $P$ is the pressure. Moreover, the bilinear term is given as follows:
\begin{align*}
    Q(\nabla u, \tau)=\tau \Omega-\Omega\tau-b(D(u)\tau+\tau D(u)),
\end{align*}
where $b\in[-1, 1]$, the vorticity tensor is given by $\Omega=\frac {\nabla u-(\nabla u)^T} {2}$ and the deformation tensor is defined by $D(u)=\frac {\nabla u+(\nabla u)^T} {2}$. Here, $a$ represents the damping coefficient and is inversely proportional to the Weissenberg number $W_e$, the dimensionless ratio of the polymer relaxation time to a characteristic flow time. The viscosity coefficient $\nu$ and the diffusion coefficient $\mu$ are non-negative. 

The Oldroyd-B model describes the flow behavior of viscoelastic fluids and combines both viscous and elastic properties. From the viewpoint of kinetic theory, the classical model arises from a microscopic description of dilute polymer solutions in which polymer molecules are idealized as Hookean dumbbells. The model characterizes stress as a combination of a Newtonian viscous component
and a viscoelastic component, effectively capturing phenomena including stress relaxation and creep. This makes it particularly useful for studying polymer solutions, biological fluids, and other
complex materials. For more physical background and detailed derivation, see \cite{CheminMasmoudi2001,DoiEdwards1988,Oldroyd1950,Oldroyd1958}.

The model with velocity viscosity and no stress diffusion
($\nu>0$ and $\mu=0$) has received considerable attention, particularly regarding the long-time behavior of the solution. One refers to \cite{CheminMasmoudi2001,ChenHao2019,LionsMasmoudi2000,Zhai2021,ZhaiDanLi2022,Zhu2018,ZiFangZhang2014} and the references therein.
We focus on the inviscid case $\nu=0$ and $\mu>0$. Taking $\alpha=\mu=1$ without loss of generality, we consider such a generalized system 
\begin{align}\label{eq0}
\left\{\begin{array}{l}
\partial_tu+u\cdot\nabla u+\nabla P ={\rm div}~\tau,~~~~{\rm div}~u=0, \\ [1ex]
    \partial_t\tau+u\cdot\nabla\tau+(-\Delta)^{\beta}\tau+a\tau+Q(\nabla u,\tau)=D(u),\\ [1ex]
u|_{t=0}=u_0,~~\tau|_{t=0}=\tau_0, \\[1ex]
\end{array}\right.
\end{align}
where $a \in [0,1],\beta>0$ and the fractional Laplacian $(-\Delta)^{\beta}$ is defined by
	$$
	(-\Delta)^{\beta}\tau=\mathscr{F}^{-1}(|\xi|^{2\beta}\widehat{\tau}),\quad\quad \widehat{\tau}(\xi,t)=\mathscr{F}\tau(\xi,t)=\int_{\mathbb{R}^d}e^{-ix\cdot\xi}\tau(x,t) dx.
	$$
For the case $\beta=1$,
when the damping mechanism for $\tau$ exists, Elgindi and Rousset \cite{ElgindiRousset2015} established a global large solution by building a new quantity. Later, Liu and Elgindi extended
these results to the 3D in \cite{ElgindiLiu2015}. In two dimensions, Deng, Luo, Yin \cite{DLYweaksol} constructed global weak solutions and derived decay estimates under an additional low-frequency assumption. For fractional stress diffusion, Constantin, Wu, Zhao and Zhu \cite{ConstantinWuZhaoZhu2021} proved global
well-posedness for small initial data in $H^r(\mathbb R^d)$,
where $d=2,3$, $r>1+d/2$, $1/2\leq\beta\leq1$, and their results were subsequently enhanced to $H^{2\beta}(\mathbb{R}^2)$ and $H^{2\beta+\frac{1}{2}}(\mathbb{R}^3)$ in \cite{liangluoyin,luliangyin}. Wu and Zhao \cite{WuZhao2022} established global well-posedness in homogeneous hybrid Besov spaces. The decay of solutions with fractional stress diffusion has also
been studied. For $a=0$, Wang, Wu, Xu and
Zhong~\cite{WangWuXuZhong2022} obtained sharp decay estimates
for the velocity and the projected stress divergence.
In two dimensions, Luo, Luo and Yin~\cite{LuoLuoYinDecay}
established the optimal $L^2$ decay rate for the highest Sobolev
derivative of the solution. Liang, Luo and Yin~\cite{liangluoyin}
obtained optimal decay at lower Sobolev regularity for $a=0$.

Substantial progress has also been made in critical Besov spaces. Wu and Zhao \cite{WuZhao2022} showed for $\frac{1}{2}\le \beta\le 1$ that if 
\[\|u_0\|_{\dot{B}_{2,1}^{\frac{d}{2}+1-2\beta} \cap \dot{B}_{2,1}^{\frac{d}{2}+2\beta-1}} + \|\tau_0\|_{\dot{B}_{2,1}^{\frac{d}{2}+1-2\beta} \cap \dot{B}_{2,1}^{\frac{d}{2}}} \leq \varepsilon,\]
then the system (\ref{eq0}) has a unique global solution $(u,\tau)$ in 
\[
\left( \dot{B}_{2,1}^{\frac{d}{2}+1-2\beta} \cap \dot{B}_{2,1}^{\frac{d}{2}+2\beta-1}\right) \times \left( \dot{B}_{2,1}^{\frac{d}{2}+1-2\beta} \cap \dot{B}_{2,1}^{\frac{d}{2}}\right).
\]
Note that, for $\beta=1$, $\dot{B}_{2,1}^{\frac{d}{2}+1}\hookrightarrow \dot{B}^{1}_{\infty,1}$ and $\dot{B}_{2,1}^{\frac{d}{2}}\hookrightarrow \dot{B}^0_{\infty,1}$. In the borderline case, Cheng, Luo, Yang and Yuan\cite{chengluoyangyuan} established global existence and uniqueness for small data in \[\left(H^1\cap B^1_{\infty,1}\right)\times\left(H^1\cap B^0_{\infty,1}\right) \]for both $\mathbb{R}^2$ and $\mathbb{R}^3$ with $a\in[0,1]$.
Furthermore, especially for $d=2$, they derived the associated results in \[\left(L^2\cap B^1_{\infty,1}\right)\times\left(L^2\cap B^0_{\infty,1}\right)\]
with $a\in (0,1]$, where they emphasized that the damping effect is the key to reducing the regularity of $\tau$. 

The high-frequency analysis of the linearized system in \cite{WuZhao2022} and the structural variable $\Gamma$ introduced in \cite{ElgindiRousset2015} motivate our estimates in $L^2$ and borderline Besov space. We prove global existence and uniqueness for $\frac{1}{2}<\beta\le1$ in both 2D and 3D, including the undamped case $a=0$. Precisely, our main result states as follows:
\begin{theo}\label{thm1}
        Let $d\in\{2,3\}$, $a\in[0,1]$ and $\beta\in (\frac{1}{2},1]$. Assume a divergence-free field $u_0\in L^2\cap B^{2\beta-1}_{\infty,1}$ and a symmetric matrix $\tau_0\in L^2\cap B^0_{\infty,1}$. There exists a constant $\epsilon>0$ small enough such that if
        \[
\left\| u_0 \right\|_{L^2 \cap B_{\infty,1}^{2\beta-1}} + \left\| \tau_0 \right\|_{L^2 \cap B_{\infty,1}^{0}} \le \epsilon,
\]
then the system (\ref{eq0}) has a unique global solution
\((u, \tau) \in (L^2 \cap B_{\infty,1}^{2\beta-1}) \times (L^2 \cap B_{\infty,1}^{0})\).

Moreover, we have the following estimate
\begin{align}\label{thm1_1}
\sup_{t \ge 0}& \big( \|(u, \tau)(t)\|^2_{L^2} + \|u(t)\|_{B_{\infty, 1}^{2\beta-1}} + \|\tau(t)\|_{B_{\infty, 1}^0} \big) \\ 
&+ \int_0^\infty \left(\|u\|_{B^1_{\infty,1}}^h+\|\tau\|_{B^{2\beta}_{\infty,1}}^h+\|\nabla u^l\|_{L^2}^2 + \|\Lambda^\beta \tau\|_{L^2}^2 + a \|\tau\|_{L^2}^2 \right) dt \le C_\beta \epsilon. \nonumber
\end{align}

\end{theo}
\begin{rema}
The present proof breaks down at $\beta=\frac12$. At this endpoint, inequality (\ref{linear_absorb}) fails, which results in the linear stress term not being absorbed. Moreover, the proof of Lemma \ref{nega_cumm}, applied with $\alpha=2-2\beta$, also fails at $\alpha=1$.
\end{rema}
\begin{rema}
As we mentioned above, the embeddings
\[
\dot B_{2,1}^{\frac{d}{2}+2\beta-1}\hookrightarrow
\dot B_{\infty,1}^{2\beta-1} \qquad \text{and}
\qquad
\dot B_{2,1}^{\frac{d}{2}}\hookrightarrow \dot B_{\infty,1}^{0}
\]
imply that
Theorem~\ref{thm1} allows weaker high-frequency norms than that in Wu and Zhao\cite{WuZhao2022}.
\end{rema}
\begin{rema}
Theorem~\ref{thm1} replaces the $H^1$ assumption of
Cheng, Luo, Yang and Yuan \cite{chengluoyangyuan} with $L^2$ in both two and three dimensions for the full range
$a\in[0,1]$.
\end{rema}
\subsection{Motivations, difficulties and main ideas}
Following the frequency decomposition idea of \cite{DanchinXu2020ARMA,XinXu2021}, we first exploit the velocity–stress coupling at low frequencies. Unlike the previous works, the cross term constructed here involves only low frequencies, meaning that we extract only the low-frequency dissipation of $u$. For high frequencies, we introduce the following structural variable for $\frac{1}{2}< \beta<1$ (for convenience, we consider $d=2$ here), inspired by Elgindi and Rousset \cite{ElgindiRousset2015}:
\begin{align}\label{Gamma_beta}
    \Gamma_{\beta}\triangleq \Lambda^{2\beta-2}\omega-\mathcal{R}\tau, 
\end{align}
where \(\omega=\operatorname{curl}u\) and \(\mathcal R=-\Lambda^{-2}\operatorname{curl}\operatorname{div}\). A direct calculation then gives
\begin{align*}
    \partial_t \Gamma_{\beta}+u\cdot\nabla \Gamma_{\beta}+\frac12\Lambda^{2-2\beta} \Gamma_{\beta}
  &=\bigl(a-\frac12\Lambda^{2-2\beta}\bigr)\mathcal{R}\tau+\mathcal{R}Q(\nabla u,\tau)\\
  &\quad+[\mathcal{R},u\cdot\nabla]\tau-[\Lambda^{2\beta-2},u\cdot\nabla]\omega.
\end{align*}
Applying \(\Delta_j\) to the equation, we obtain
\begin{align*}
  & \quad (\partial_t+u\cdot\nabla)\Delta_j \Gamma_{\beta}+\frac12\Lambda^{2-2\beta}\Delta_j \Gamma_{\beta} \\ \nonumber
  &=\bigl(a-\frac12\Lambda^{2-2\beta}\bigr)\mathcal{R}\Delta_j\tau
    +\mathcal{R}\Delta_jQ(\nabla u,\tau)+\Delta_j[\mathcal{R},u\cdot\nabla]\tau
  -\Delta_j[\Lambda^{2\beta-2},u\cdot\nabla]\omega+[u\cdot \nabla,\Delta_j]\Gamma_{\beta}.
\end{align*}
However, owing to the singularity of $\mathcal{R}$ and $\Lambda^{2\beta-2}$, it is difficult to estimate the first two commutators in $L^{\infty}$(see, e.g., Lemma 4.2 in \cite{chengluoyangyuan}). Fortunately, thanks to (\ref{Gamma_beta}), we can rewrite the three commutators on the right-hand side of the above equation as
\begin{align*}
[\mathcal{R}\Delta_j,u\cdot\nabla]\tau
  -[\Lambda^{2\beta-2}\Delta_j,u\cdot\nabla]\omega.
\end{align*}
Then, by virtue of the new commutator estimates Lemma \ref{R_trans_cumm} and Lemma \ref{nega_cumm}, we can derive the estimate for $\|\Gamma_{\beta} \|_{B^0_{\infty,1}}$, especially for high frequencies.

Next, the uniqueness is established in the $L^2$ framework. Motivated by \cite{UedaDuanKawashima}, we replace the homogeneous multiplier \(\Lambda^s\) used in previous work \cite{chengluoyangyuan,ConstantinWuZhaoZhu2021,liangluoyin} with the inhomogeneous multiplier
\[
K\triangleq(I-\Delta)^{-\beta}\mathbb P\operatorname{div}.
\]
Then, for a sufficiently small constant $k$, we obtain not only 
\[\lVert v\rVert_{L^2}^{2}+\lVert \sigma\rVert_{L^2}^{2}+2k\langle v,K\sigma\rangle\sim\lVert v\rVert_{L^2}^{2}+\lVert \sigma\rVert_{L^2}^{2}
\]
but also the velocity dissipation \(\|\nabla v\|_{H^{-\beta}}^2\). Then the nonlinear terms in difference equations are controlled by fractional Leibniz-type estimate Lemma \ref{frac_laibunizi} and commutator estimate Lemma \ref{K_cumm}.

Finally, at $\beta=1$, the same high-low frequency decomposition yields the global regularity in 
\[
\left(L^2\cap B^1_{\infty,1}\right) \times \left(L^2\cap B^0_{\infty,1}\right)
\]
in both two and three dimensions including $a=0$. In two dimensions, the bound \(\|\tau^l\|_{B^0_{\infty,1}}\lesssim\|\Lambda^\beta\tau^l\|_2\) used in the fractional case fails at $\beta=1$ and we handle the case by localizing $Q$. See Section 5 for details.
\\
\textbf{Structure of the paper:} In Section 2, we give some notations and preliminaries which will be used in the sequel. In Section 3, we establish global existence for $\frac{1}{2}<\beta<1$. In Section 4, we prove uniqueness in $L^2$ framework. Finally, we treat global regularity for $\beta=1$ in Section 5.

\section{Notations and preliminaries}
Throughout the paper, $C>0$ stands for a generic harmless “constant”. For brevity, we sometimes write $f\lesssim g$ instead of $f\le Cg$. The notation $ f\sim g $ means $ f\lesssim g $ and $ g\lesssim f $. The symbol $\widehat{f}=\mathscr{F}(f)$ stands for the Fourier transform of $f$. Denote $\mathscr{F}^{-1}(f)$ the inverse Fourier transform of $f$. We also write $\Lambda^s =(-\Delta)^{{s}/{2}}$ denoting the Riesz potential and $J^s=(I-\Delta)^{{s}/{2}}$ denoting the Bessel potential.

Let us briefly recall the Littlewood-Paley decomposition and Besov spaces. 
More details may be found in Chap.2 of \cite{BCD2011}.

Let $\chi:\mathbb{R}^d\to[0,1]$ be a radial, non-negative,
smooth and radially decreasing function which is supported in
$\mathcal{B}\triangleq\{\xi:|\xi|\leq\frac{4}{3}\}$
and $\chi\equiv1$ for $|\xi|\leq\frac{3}{4}$.
Let
$\varphi(\xi)=\chi(\frac{\xi}{2})-\chi(\xi)$.
Then $\varphi$ is supported in the ring
$\mathcal{C}\triangleq
\{\xi\in\mathbb{R}^d:\frac{3}{4}\leq|\xi|\leq\frac{8}{3}\}$.
For $u\in\mathcal{S}'$, $q\in\mathbb{Z}$,
we define the Littlewood-Paley operators:
$\dot{\Delta}_q u=\mathscr{F}^{-1}(\varphi(2^{-q}\cdot)\mathscr{F}u)$,
$\Delta_q u=\dot{\Delta}_q u$ for $q\geq0$,
$\Delta_q u=0$ for $q\leq-2$ and
$\Delta_{-1}u=\mathscr{F}^{-1}(\chi\mathcal{F}u)$,
and
$S_q u=\sum_{q'\le q-1}\Delta_{q'}u$.

Consequently, we can write the following nonhomogeneous Littlewood-Paley decomposition $$Id=\sum_j \Delta_j \quad \text{in}\ \mathcal{S}'(\mathbb{R}^d),$$ 
and the homogeneous decomposition $$Id=\sum_j \dot\Delta_j\quad  \text{in}\ \mathcal{S}_h'(\mathbb{R}^d),$$ where $\mathcal{S}_h'$ stands for the space of tempered distributions $u$ such that $\dot S_j u\rightarrow 0$ as $j\rightarrow -\infty$.

Based on those dyadic blocks, Besov spaces are defined as follows.
\begin{defi}
    For \(s \in \mathbb{R}\) and \(1 \leq p, r \leq \infty\), the nonhomogeneous Besov spaces \({B}_{p,r}^s\) are defined by
    \[
{B}_{p,r}^s \triangleq \left\{ u \in \mathcal{S}' : \|u\|_{{B}_{p,r}^s} < +\infty \right\},
\]
where
\[\|u\|_{{B}_{p,r}^s} \triangleq \| (2^{js} \|{\Delta}_j u\|_{L^p}) \|_{\ell^r(\mathbb{Z})}.\]
Fix some positive integer $j_0$ (the value of which will 
follow from the proof of the main theorem), we write
\(f^l=S_{j_0}f\) and \(f^h=(I-S_{j_0})f\). Moreover, restricting the above norm to the low or high frequencies parts of distributions 
will be crucial in our approach. For example, cf. \cite{DanchinXu2020ARMA}, we set\footnote{Note that for technical reasons, we need a small overlap between low and high frequencies. We refer the reader to \cite{DanchinXu2020ARMA}.}
\[
\|u\|_{{B}_{p,1}^s}^l \triangleq \sum_{j \leq j_0} 2^{js} \|{\Delta}_j u\|_{L^p} \quad \text{and} \quad \|u\|_{{B}_{p,1}^s}^h \triangleq \sum_{j \geq j_0-1} 2^{js} \|{\Delta}_j u\|_{L^p},
\]
\end{defi}    
Next we recall nonhomogeneous Bony's decomposition and some results concerning continuity of the paraproduct operator.
\begin{defi}
    Let $u$ and $v$ be tempered distributions in $\mathcal{S}'$. Then the nonhomogeneous $\rm paraproduct$ of $v$ by $u$ is defined as follows:
		\begin{align*}
			{T}_u v = \sum_{j} {S}_{j-1}u{\Delta}_j v,
		\end{align*}
		and the nonhomogeneous $\rm remainder$ of $u$ and $v$ is defined by
		\begin{align*}
			{R}(u,v) = \sum_{|k-j|\leq1} {\Delta}_{k} u {\Delta}_{j} v.
		\end{align*}
		At least formally, we obtain the so-called Bony's decomposition:
		\begin{align*}
        uv={T}_u v + {T}_v u + {R}(u,v).
		\end{align*}
\end{defi}
\begin{lemm}\cite{BCD2011}\label{Toperator}	    	
		There exists a constant $C$ such that for any real number $s$ and any $(p,r)$ in $[1,\infty]^2$, we have, for any $(u,v)$ in $L^{\infty} \times {B}^s_{p,r}$,
		\begin{align*}
			\|{T}_u v\|_{{B}^s_{p,r}} \leq C^{1+|s|} \|u\|_{L^{\infty}}\|v\|_{{B}^s_{p,r}}.
		\end{align*}
		Moreover, for any $(s,t)$ in $\mathbb{R} \times (-\infty,0)$ and any $(p,r_1,r_2)$ in $[1,\infty]^3$, we have, for any $(u,v)\in {B}^t_{\infty,r_1}\times{B}^s_{p,r_2}$,
		\begin{align*}
			\|{T}_u v\|_{{B}^{s+t}_{p,r}} \leq \frac{C^{1+|s+t|}}{-t} \|u\|_{{B}^{t}_{\infty,r_1}}\|v\|_{{B}^s_{p,r_2}},
		\end{align*}
		with $\frac{1}{r}=\min\{1,\frac{1}{r_1}+\frac{1}{r_2}\}$.
	\end{lemm}
	\begin{lemm}\cite{BCD2011}\label{Roperator}
		A constant $C$ exists which satisfies the following inequalities. Let $(s_1,s_2)\in\mathbb{R}^2$ and $(p_1,p_2,r_1,r_2) \in [1,\infty]^4$. Assume that $$\frac{1}{p}=\frac{1}{p_1}+\frac{1}{p_2}\leq1~~~~~\text{and}~~~~~\frac{1}{r}=\frac{1}{r_1}+\frac{1}{r_2}\leq1.$$
		If $s_1+s_2>0$, for any $(u,v)\in {B}^{s_1}_{p_1,r_1}\times {B}^{s_2}_{p_2,r_2}$, then we have
		\begin{align*}
			\|{R}(u,v)\|_{{B}^{s_1+s_2}_{p,r}} \leq \frac{C^{1+|s_1+s_2|}}{s_1+s_2} \|u\|_{{B}^{s_1}_{p_1,r_1}}\|v\|_{{B}^{s_2}_{p_2,r_2}}.
		\end{align*}
    \end{lemm}

The following \(L^\infty\) estimate for transport-diffusion equations will be used in subsequent sections.
\begin{lemm}\label{tran_infty}
Let $0<\gamma<2$, $\nu>0$, $a\geq0$ and $j\geq0$.
Assume that $f\in L^\infty(0,T;L^\infty)$ and that $\Delta_j f$
satisfies the following equation:
\[
(\partial_t+u\cdot\nabla)\Delta_j f
+\nu\Lambda^\gamma\Delta_j f+a\Delta_j f=F_j.
\]
Then there exists a constant $c>0$, independent of $j$, such that
\[
\frac{d}{dt}\|\Delta_j f\|_{L^\infty}
+c\nu 2^{j\gamma}\|\Delta_j f\|_{L^\infty}
+a\|\Delta_j f\|_{L^\infty}
\leq\|F_j\|_{L^\infty}
\]
for almost every $t\in(0,T)$.
\end{lemm}

\begin{proof}
Set $f_j=\Delta_j f$.
By Bernstein's inequality and the equation, we have
$\partial_t f_j\in L^1(0,T;L^\infty)$.
For almost every $t$, take a maximizing sequence $\{x_n\}$ such that
\[
|f_j(t,x_n)|\to\|f_j(t)\|_{L^\infty}.
\]
Then $\nabla f_j(t,x_n)\to0$ and
\[
\frac{d}{dt}\|f_j(t)\|_{L^\infty}
=\lim_{n\to\infty}\operatorname{sgn}(f_j(t,x_n))
\partial_t f_j(t,x_n).
\]
By Lemma 2.1
of \cite{LiDong2024}, we have
\[
\|f_j-h\Lambda^\gamma f_j\|_{L^\infty}
\leq e^{-ch2^{j\gamma}}\|f_j\|_{L^\infty}+O(h^2).
\]
Letting first $n\to\infty$ and then $h\to0^+$ yields
\[
\liminf_{n\to\infty}\operatorname{sgn}(f_j(t,x_n))
\Lambda^\gamma f_j(t,x_n)
\geq c2^{j\gamma}\|f_j(t)\|_{L^\infty}.
\]
Multiplying the equation at $x_n$ by
$\operatorname{sgn}(f_j(t,x_n))$ and passing to the limit, we obtain
\[
\frac{d}{dt}\|f_j\|_{L^\infty}
+c\nu 2^{j\gamma}\|f_j\|_{L^\infty}
+a\|f_j\|_{L^\infty}
\leq\|F_j\|_{L^\infty}.
\]
This completes the proof.
\end{proof}

The following commutator estimates and product estimates will be used in subsequent sections.
\begin{lemm}\label{frac_laibunizi}\cite{Grafakos03062014,KatoPonce1988}
Assume that $s>0$, $p, p_1,p_2,p_3, p_4 \in (1,\infty]$ and $\frac{1}{p}=\frac{1}{p_1}+\frac{1}{p_2}=\frac{1}{p_3}+\frac{1}{p_4}$. Then we obtain
\begin{flalign*}
\text{(1)} && \|\Lambda^{s}\left(fg\right)\|_{L^{p}} &\leq C\left(\|f \|_{L^{p_{1}}}\|\Lambda^{s}g\|_{L^{p_{2}}} + \|g\|_{L^{p_ {3}}}\|\Lambda^{s}f\|_{L^{p_{4}}}\right), && \\
\text{(2)} && \|J^{s}\left(fg\right)\|_{L^{p}} &\leq C\left(\|f \|_{L^{p_{1}}}\|J^{s}g\|_{L^{p_{2}}} + \|g\|_{L^{p_ {3}}}\|J^{s}f\|_{L^{p_{4}}}\right). &&
\end{flalign*}
\end{lemm}
\begin{lemm}\label{paicu}\cite{PaicuZarnescu2011}
Assume \(p,r,s\in[1,\infty]\) and
$ \frac{1}{p}=\frac{1}{r}+\frac{1}{s}.$ 
Then, for every \(j\geq -1\), we obtain 
\[
    \|[\Delta_j,f]g\|_{L^p}
    \leq C 2^{-j}\|\nabla f\|_{L^r}\|g\|_{L^s}.
\]
The constant \(C\) depends only on the Littlewood--Paley cutoffs.
\end{lemm}
\begin{lemm}\label{cumm_trans}
Let $v$ be divergence free. There exists a constant $C$ such that 
   \begin{align*}
       \left\|\left(\left\|[\Delta_j,v\cdot\nabla]f\right\|_{L^\infty}\right)_j\right\|_{l^1} \le C \|\nabla v\|_{L^{\infty}}\|f\|_{B^0_{\infty,1}}.
   \end{align*} 
   
\end{lemm}
\begin{proof}
    The lemma is a direct corollary of Lemma 2.100 in \cite{BCD2011}.
\end{proof}

\begin{lemm}\label{R_trans_cumm}
    Let $v$ be divergence free and $\mathcal{R} \triangleq -\Lambda^{-2}\operatorname{curl}\operatorname{div}$. There exists a constant C such that 
   \[ 
   \sum_{j\geq0}\left\|[\mathcal{R}\Delta_j,v\cdot\nabla]f\right\|_{L^\infty} \le C \|\nabla v\|_{L^{\infty}}\|f\|_{B^0_{\infty,1}}.
   \]
\end{lemm}
\begin{proof}
    For $j\geq0$, since $\widehat{\mathcal{R}\Delta_j}$ is supported in an annulus away
from the origin, the result follows from a standard transport commutator estimate (e.g. Lemma 2.100 in \cite{BCD2011}). We omit the details.
\end{proof}

\begin{lemm}\label{nega_cumm}
 Let $u$ be divergence free and $0<\alpha<1$. There exists a constant C, such that
\[
   \sum_{j\geq0}\left\| [u\cdot\nabla,\Lambda^{-\alpha}\Delta_j]f\right\|_{L^\infty}
  \le C\left\| \nabla u\right\|_{L^\infty}\left\| f\right\|_{B_{\infty,1}^{-\alpha}}.
\]
\end{lemm}
\begin{proof}
    Firstly, we split the commutator into three parts:
\begin{align*}
  \sum_{j\geq0}\left\| [u\cdot\nabla,\Lambda^{-\alpha}\Delta_j]f\right\|_{L^\infty}
  &\lesssim\sum_{j\geq0}\sum_{|q-j|\leq4}
     \left\| [u\cdot\nabla,\Lambda^{-\alpha}\Delta_j]\Delta_q f\right\|_{L^\infty}\\
  &\quad+\sum_{j\geq0}\sum_{q\leq j-5}
     \left\| [u\cdot\nabla,\Lambda^{-\alpha}\Delta_j]\Delta_q f\right\|_{L^\infty}\\
  &\quad+\sum_{j\geq0}\sum_{q\geq j+5}
     \left\| [u\cdot\nabla,\Lambda^{-\alpha}\Delta_j]\Delta_q f\right\|_{L^\infty}\\
  &\triangleq A_1+A_2+A_3.
\end{align*}
We note that the symbol of $\Lambda^{-\alpha}\Delta_j$ is
$|\xi|^{-\alpha}\varphi(2^{-j}\xi)$, whose support is away from the origin,
and set $\phi_j\triangleq\mathcal F^{-1}(|\xi|^{-\alpha}\varphi(2^{-j}\xi))$.
Direct computation tells us that
\begin{align*}
  \left\| x\nabla\phi_j\right\|_{L^1}
  &=\int_{\mathbb R^d}|x|\,
      \bigl|\nabla\mathcal F^{-1}(|\xi|^{-\alpha}\varphi(2^{-j}\xi))(x)\bigr|\,\mathrm{d} x\\
  &=2^{-j\alpha}\int_{\mathbb R^d}|y|\,
      \bigl|\nabla\mathcal F^{-1}(|\xi|^{-\alpha}\varphi(\xi))(y)\bigr|\,\mathrm{d} y\\
  &=2^{-j\alpha}\int_{\mathbb R^d}|y|\,
      \bigl|\mathcal F^{-1}(\mathrm{i}\xi|\xi|^{-\alpha}\varphi(\xi))(y)\bigr|\,\mathrm{d} y.
\end{align*}
Since $
i\xi|\xi|^{-\alpha}\varphi(\xi)
\in C_c^\infty(\mathbb R^d)
$, its inverse Fourier transform belongs to the Schwartz space, which implies that 
\[
  \int_{\mathbb R^d}|y|\,
  \bigl|\mathcal F^{-1}(\mathrm{i}\xi|\xi|^{-\alpha}\varphi(\xi))(y)\bigr|\,\mathrm{d} y
  \leq C_\alpha,
\]
where $C_\alpha$ is a constant depending only on $\alpha$. Thus we get
\[
  \left\| x\nabla\phi_j\right\|_{L^1}\lesssim 2^{-j\alpha}.
\]
Using the convolution representation, we have that
\begin{align*}
  &\quad \left\| [u\cdot\nabla,\Lambda^{-\alpha}\Delta_j]\Delta_q f\right\|_{L^\infty}\\
  &=\left\| u\cdot(\nabla\phi_j*\Delta_q f)-\nabla\phi_j*(u\,\Delta_q f)\right\|_{L^\infty}\\
  &=\left\| \int_{\mathbb R^d}(\nabla\phi_j)(x-y)\cdot
     (u(x)-u(y))\,\Delta_q f(y)\,\mathrm{d} y\right\|_{L^\infty}\\
  &=\left\|\int_{\mathbb R^d}(\nabla\phi_j)(x-y)\cdot
     \bigl[(x-y)\cdot\nabla u(y+t(x-y))\bigr]\,\Delta_q f(y)\,\mathrm{d} y\right\|_{L^\infty}\\
  &\lesssim\left\| x\nabla\phi_j\right\|_{L^1}\left\| \nabla u\right\|_{L^\infty}\left\| \Delta_q f\right\|_{L^\infty}\\
  &\lesssim 2^{-j\alpha}\left\| \nabla u\right\|_{L^\infty}\left\| \Delta_q f\right\|_{L^\infty}.
\end{align*}
Then we obtain
\begin{align*}
  A_1
  &\lesssim\sum_{j\geq0}\sum_{|q-j|\leq4}2^{(q-j)\alpha}
     \left\| \nabla u\right\|_{L^\infty}2^{-q\alpha}\left\| \Delta_q f\right\|_{L^\infty}\\
  &\lesssim\left\| \nabla u\right\|_{L^\infty}\sum_{q\geq-1}2^{-q\alpha}\left\| \Delta_q f\right\|_{L^\infty}\\
  &\lesssim\left\| \nabla u\right\|_{L^\infty}\left\| f\right\|_{B_{\infty,1}^{-\alpha}}.
\end{align*}
For $q\leq j-5$, $\Lambda^{-\alpha}\Delta_j\Delta_q f=0$. Since $\mathrm{div} ~u=0$, we can write
\[
  [u\cdot\nabla,\Lambda^{-\alpha}\Delta_j]\Delta_q f
   =-\Lambda^{-\alpha}\Delta_j(u\cdot\nabla\Delta_q f).
\]
Hence,
\begin{align*}
  A_2
  &\lesssim\sum_{j\geq0}\sum_{q\leq j-5}
    \left\| \Lambda^{-\alpha}\Delta_j\left(\sum_{|p-j|\leq4}\Delta_pu\cdot\nabla\Delta_q f\right)\right\|_{L^\infty}\\
  &\lesssim\sum_{j\geq0}\sum_{q\leq j-5}2^{-j\alpha}\,2^{-j}
    \sum_{|p-j|\leq4}\|\Delta_p\nabla u\|_{L^{\infty}}\ 2^q\left\| \Delta_q f\right\|_{L^\infty}\\
  &\lesssim\left\| \nabla u\right\|_{L^\infty}\sum_{j\geq0}\sum_{q\leq j-5}
    2^{(q-j)(1+\alpha)}\,2^{-q\alpha}\left\| \Delta_q f\right\|_{L^\infty}\\
  &\lesssim\left\| \nabla u\right\|_{L^\infty}\left\| f\right\|_{B_{\infty,1}^{-\alpha}}.
\end{align*}
Since $\operatorname{div} u=0$, for $q\geq j+5$, we get
\[
  [u\cdot\nabla,\Lambda^{-\alpha}\Delta_j]\Delta_q f
  =-\Lambda^{-\alpha}\operatorname{div}\Delta_j(u\,\Delta_q f).
\]
Then we have
\begin{align*}
  A_3 &\lesssim\sum_{j\geq0}\sum_{q\geq j+5}\left\|\Lambda^{-\alpha}\operatorname{div}\Delta_j
\left(\sum_{|p-q|\leq1}\Delta_pu\Delta_q f\right)
\right\|_{L^\infty}
  \\
  &\lesssim\sum_{j\geq0}\sum_{q\geq j+5}2^{j(1-\alpha)}
\sum_{|p-q|\leq1}
\|\Delta_pu\|_\infty\|\Delta_q f\|_{L^\infty}\\
  &\lesssim\sum_{j\geq0}\sum_{q\geq j+5}2^{j(1-\alpha)}2^{-q}2^{q\alpha}
     \left\| \nabla u\right\|_{L^\infty}\,2^{-q\alpha}\left\| \Delta_q f\right\|_{L^\infty}\\
  &\lesssim\left\| \nabla u\right\|_{L^\infty}\left\| f\right\|_{B_{\infty,1}^{-\alpha}}.
\end{align*}
We thus complete the proof of the lemma.
\end{proof}

\begin{lemm}\label{K_cumm}
   Let $u$ be divergence free, $\frac{1}{2}<\beta\le 1$ and $K\triangleq(I-\Delta)^{-\beta}\mathbb{P}\operatorname{div}$. There exists a constant C, such that
   \[
  \lVert [u\cdot\nabla,K]f\rVert_{L^2}\le C\lVert \nabla u\rVert_{L^\infty}\lVert f\rVert_{L^2}.
\]
\end{lemm}
\begin{proof}
        Define $h$ by $h*f=Kf$. Then we obtain that
\[
  [u\cdot\nabla,K]f=\int\nabla h(x-y)\cdot(u(x)-u(y))\,f(y)\,\mathrm{d} y.
\]
It follows that 
\[
  \lVert [u\cdot\nabla,K]f\rVert_{L^2}\lesssim
  \lVert x\nabla h\rVert_{L^1}\lVert \nabla u\rVert_{L^\infty}\lVert f\rVert_{L^2}.
\]
It suffices to show that $\lVert x\nabla h\rVert_{L^1}<\infty$. Using homogeneous Littlewood-Paley decomposition, we get
\[
  \int |x|\,|\nabla h|\,\mathrm{d} x\lesssim
    \sum_{j<0}\int |x|\,|\dot\Delta_j\nabla h|\,\mathrm{d} x
    +\sum_{j\geq0}\int |x|\,|\dot\Delta_j\nabla h|\,\mathrm{d} x.
\]
The symbol of $K$ is given by
\[
  (1+|\xi|^2)^{-\beta}\left(I-\frac{\xi\otimes\xi}{|\xi|^2}\right)\mathrm{i}\xi_k.
\]
We consider the symbol on the annulus $|\xi|\sim 2^j$. For $j<0$, we have $|\xi|\lesssim 1$. Thus, the symbol of $K$ is of order one and
\[
  |\partial_\xi\widehat K(\xi)|\lesssim 1.
\]
For $j>0$, we have $(1+|\xi|^2)^{-\beta}\sim|\xi|^{-2\beta}$. Thus, the symbol of
$K$ is of order $1-2\beta$ and
\[
  |\partial_\xi\widehat K(\xi)| \lesssim|\xi|^{-2\beta}.
\]
Since $\beta >\frac{1}{2}$, following the similar procedure for $\lVert x\nabla\phi_j\rVert_{L^1}$ in the proof of Lemma \ref{nega_cumm}, we get
\[
  \int |x|\,|\nabla h|\,\mathrm{d} x\lesssim
  \sum_{j\leq0}2^j+\sum_{j\geq0}2^{j(1-2\beta)}<\infty.
\]
We thus complete the proof of the lemma.\qedhere
\end{proof}

\section{Global existence for $\frac{1}{2}<\beta<1$}
In this section, we establish the global existence of system (\ref{eq0}) for $\frac{1}{2}<\beta<1$. The local existence can be established via a standard procedure, see \cite{chengluoyangyuan}. Here, we just give a global priori estimate (\ref{thm1_1}). Assume that 
\begin{align*}
  \sup_{t \in [0,T]} \big( &\|(u, \tau)(t)\|^2_{L^2} + \|u(t)\|_{B_{\infty, 1}^{2\beta-1}} + \|\tau(t)\|_{B_{\infty, 1}^0} \big) 
\le \delta.
\end{align*}
For convenience, we use the following notations for \(d\in\{2,3\}\):
\begin{align*}
 E_l&\triangleq\|(u,\tau)\|_{L^2}, &
 E_h&\triangleq\|u\|_{B^{2\beta-1}_{\infty,1}}^h+\|\tau\|_{B^0_{\infty,1}}^h,\\
 D_l^2&\triangleq\|\nabla u^l\|_{L^2}^2+\|\Lambda^\beta\tau\|_{L^2}^2+a\|\tau\|_{L^2}^2, &
 D_h&\triangleq\|u\|_{B^1_{\infty,1}}^h+\|\tau\|_{B^{2\beta}_{\infty,1}}^h .
\end{align*}
We first close the \(L^2\) energy by constructing low-frequency dissipation.

\subsection{Closure of \(L^2\) Energy}
We shall prove  \begin{align}\label{boot_l}
  \frac{{d}}{{d}t}E_l^2+D_l^2
    \le C\left( E_lD_l^2+E_l^2D_h\right).
\end{align}
\begin{proof}[Proof of (\ref{boot_l})]
A standard \(L^2\) inner product tells us
\[
\frac{1}{2}\frac{d}{dt} \left\| (u, \tau) \right\|_{L^2}^2 + \left\| \Lambda^\beta \tau \right\|_{L^2}^2 + a \left\| \tau \right\|_{L^2}^2
= -\langle Q(\nabla u, \tau), \tau \rangle.
\]
Using H\"older's inequality, we get
\[
\begin{aligned}
\left| \langle Q(\nabla u, \tau), \tau \rangle \right|
&\lesssim \left\| \nabla u^l \right\|_{L^{\frac{d}{\beta}}} \left\| \tau \right\|^2_{L^{\frac{2d}{d-\beta}}} + \left\| \nabla u^h \right\|_{L^{\infty}} \left\| \tau \right\|_{L^2}^2\\
&\lesssim \left\| \nabla u^l \right\|_{L^2} \left\| \Lambda^\beta \tau \right\|_{L^2} \left\| \tau \right\|_{L^2} + \left\| \nabla u^h\right\|_{L^{\infty}} \left\| \tau \right\|_{L^2}^2.
\end{aligned}
\]
Hence,
\begin{align}\label{low_1}
    \frac{1}{2}\frac{d}{dt} \left\| (u, \tau) \right\|_{L^2}^2 + \left\| \Lambda^\beta \tau \right\|_{L^2}^2 + a \left\| \tau \right\|_{L^2}^2
\lesssim \left\| \nabla u^l \right\|_{L^2} \left\| \Lambda^\beta \tau \right\|_{L^2} \left\| \tau \right\|_{L^2} + \left\| \nabla u^h\right\|_{L^{\infty}} \left\| \tau \right\|_{L^2}^2.
\end{align}
We add the following low-frequency cross term to recover the dissipation of \(u\).
Let \(\eta > 0\) be a sufficiently small constant to be determined later. We then obtain from \eqref{eq0} that
\begin{align}\label{low_2}
  & \quad\frac{{d}}{{d}t}\langle u^l,\eta\operatorname{div}\tau^l\rangle
    +\frac{\eta}{2}\left\| \nabla u^l\right\|_{L^2}^{2} \\ \nonumber
  &=\eta\langle \mathbb{P}\operatorname{div}\tau^l,\operatorname{div}\tau^l\rangle
    -\eta\langle (\Lambda^{2\beta}+a)\operatorname{div}\tau^l,u^l\rangle
    -\eta\langle \mathbb{P}(u\cdot\nabla u)^l,\operatorname{div}\tau^l\rangle \\ \nonumber
  &\quad-\eta\langle \operatorname{div}(u\cdot\nabla\tau)^l,u^l\rangle
    -\eta\langle \operatorname{div} Q(\nabla u,\tau)^l,u^l\rangle\\ \nonumber
  &\triangleq\sum_{i=1}^{5}I_i,
\end{align}
where $\mathbb{P}$ denotes the Leray projector. For sufficiently small \(\eta\), we note that 
\[
\frac12\|(u,\tau)\|_{L^2}^2
+\eta\langle\mathbb P\operatorname{div}\tau^\ell,u^\ell\rangle
\sim \|(u,\tau)\|_{L^2}^2.
\]
due to the low-frequency cut-off.
In view of $\beta<1$, H\"older's and Young's
inequalities immediately give us that
\[
  |I_1|+|I_2|\leq \frac{\eta}{4}\left\| \nabla u^l\right\|_{L^2}^{2}
  +C\eta\bigl(\left\| \Lambda^\beta\tau\right\|_{L^2}^{2}+a^2\left\| \tau\right\|_{L^2}^{2}\bigr).
\]
Since $\operatorname{div} u=0$, we can write $I_3$ as
\[
  I_3=\eta\langle\left( u^l\otimes u^l+u^l\otimes u^h+u^h\otimes u\right)^l,\mathbb{P}\nabla\operatorname{div} \tau^l\rangle.
\]
It follows that
\begin{align*}
  |I_3| &\lesssim
    \bigl(\left\| u^l\right\|_{L^2}\left\| \nabla u^l\right\|_{L^2}+\left\| u^l\right\|_{L^2}\left\| u^h\right\|_{L^\infty}
          +\left\| u^h\right\|_{L^\infty}\left\| u\right\|_{L^2}\bigr)\left\| \Lambda^\beta\tau^l\right\|_{L^2} \\
  &\lesssim \left\| u\right\|_{L^2}\left\| \nabla u^l\right\|_{L^2}\left\| \Lambda^\beta\tau\right\|_{L^2}
            +\left\| u\right\|_{L^2}\left\| \tau\right\|_{L^2}\left\| \nabla u^h\right\|_{L^\infty}.
\end{align*}
Using $\operatorname{div} u=0$ again, we have
\begin{align*}
  |I_4| 
    \lesssim \left\| u\right\|_{L^2}\left\| \tau\right\|_{L^{\frac{2d}{d-2\beta}}}\left\| \nabla u^l\right\|_{L^{\frac{d}{\beta}}} 
  \lesssim \left\| u\right\|_{L^2}\left\| \Lambda^\beta\tau\right\|_{L^2}\left\| \nabla u^l\right\|_{L^2}.
\end{align*}
Similarly, a split of the velocity gives 
\begin{align*}
  |I_5| 
  &\lesssim \left(\left\| \nabla u^l\right\|_{L^{\infty}}+\left\| \nabla u^h\right\|_{L^\infty}\right)\left\| \tau\right\|_{L^2}\left\| \nabla u^l\right\|_{L^2} \\
  &\lesssim \left\| \tau\right\|_{L^2}\left\| \nabla u^l\right\|_{L^2}^{2}
    +\left\| u\right\|_{L^2}\left\| \tau\right\|_{L^2}\left\| \nabla u^h\right\|_{L^\infty}.
\end{align*}
Inserting the estimates above in (\ref{low_2}) and choosing $\eta$ sufficiently small, together with (\ref{low_1}), we obtain (\ref{boot_l}).

\end{proof}

\subsection{Closure of Besov Energy}
\indent 
Now we turn to the closure of Besov energy and the proof of (\ref{thm1_1}).
\begin{proof}[Proof of (\ref{thm1_1})]
Applying \(\Lambda^{2\beta-2}\) to the vorticity equation and subtracting the equation for \(\mathcal R\tau\), we get
\begin{align*}
  \partial_t \Gamma_{\beta}+u\cdot\nabla \Gamma_{\beta}+\frac12\Lambda^{2-2\beta} \Gamma_{\beta}
  &=\bigl(a-\frac12\Lambda^{2-2\beta}\bigr)\mathcal{R}\tau+\mathcal{R}Q(\nabla u,\tau)
  +[\mathcal{R},u\cdot\nabla]\tau\\
  &\quad-[\Lambda^{2\beta-2},u\cdot\nabla]\omega+\mathbf{1}_{\{d=3\}}\Lambda^{2\beta-2}(\omega\cdot\nabla u).
\end{align*}
Applying $\Delta_j$ to it yields
\begin{align}\label{eq_local_gamma}
   (\partial_t+u\cdot\nabla)\Delta_j \Gamma_{\beta}+\frac12\Lambda^{2-2\beta}\Delta_j \Gamma_{\beta} 
  &=\bigl(a-\frac12\Lambda^{2-2\beta}\bigr)\mathcal{R}\Delta_j\tau
    +\mathcal{R}\Delta_jQ(\nabla u,\tau)+[\mathcal{R}\Delta_j,u\cdot\nabla]\tau
    \\ \nonumber
  &\quad -[\Lambda^{2\beta-2}\Delta_j,u\cdot\nabla]\omega+\mathbf{1}_{\{d=3\}}\Lambda^{2\beta-2}\Delta_j(\omega\cdot\nabla u).
\end{align}
In view of Lemma \ref{tran_infty}, we obtain
\begin{align}\label{gamma_h}
  &\quad \frac{{d}}{{d}t}\lVert \Gamma_{\beta}\rVert_{B_{\infty,1}^{0}}^{h}+\frac12\lVert \Gamma_{\beta}\rVert_{B_{\infty,1}^{2-2\beta}}^{h}\\ \nonumber
  &\lesssim a\lVert \tau\rVert_{B_{\infty,1}^{0}}^{h}+\lVert \Lambda^{2-2\beta}\tau\rVert_{B_{\infty,1}^{0}}^{h}
    +\lVert \mathcal{R}Q(\nabla u,\tau)\rVert_{B_{\infty,1}^{0}}^{h}\\ \nonumber
  &\quad+\sum_{j\geq0}\lVert [\mathcal{R}\Delta_j,u\cdot\nabla]\tau\rVert_{L^\infty}
    +\sum_{j\geq0}\lVert [\Lambda^{2\beta-2}\Delta_j,u\cdot\nabla]\omega\rVert_{L^\infty}+\|\mathbf{1}_{\{d=3\}} (\omega\cdot\nabla u)\|^h_{B^{2\beta-2}_{\infty,1}}\\ \nonumber
  &\triangleq a\lVert \tau\rVert_{B_{\infty,1}^{0}}^{h}+\lVert \Lambda^{2-2\beta}\tau\rVert_{B_{\infty,1}^{0}}^{h}+J_1+J_2+J_3+J_4.
\end{align}
Using Lemma \ref{Toperator} and Lemma \ref{Roperator}, we have 
\begin{align*}
  J_1
  &\lesssim\lVert Q(\nabla u,\tau)\rVert_{B_{\infty,1}^{0}}^{h}\\
  &\lesssim\lVert T_{\nabla u}\tau\rVert_{B_{\infty,1}^{0}}^{h}+\lVert T_\tau\nabla u\rVert_{B_{\infty,1}^{0}}^{h}
     +\lVert R(\nabla u,\tau)\rVert_{B_{\infty,1}^{0}}^{h}\\
  &\lesssim\lVert \nabla u\rVert_{B_{\infty,1}^{0}}\lVert \tau\rVert_{B_{\infty,1}^{0}}+\lVert R(\nabla u,\tau)\rVert_{B_{\infty,1}^{2\beta-1}}^{h}\\
  &\lesssim\lVert \nabla u\rVert_{B_{\infty,1}^{0}}\lVert \tau\rVert_{B_{\infty,1}^{0}}+\lVert \nabla u\rVert_{B_{\infty,1}^{2\beta-2}}\lVert \tau\rVert_{B_{\infty,1}^{1}}\\
  &\lesssim\lVert \nabla u^l\rVert_{B_{\infty,1}^{0}}\lVert \tau^l\rVert_{B_{\infty,1}^{0}}
    +\lVert \nabla u^l\rVert_{B_{\infty,1}^{0}}\lVert \tau^h\rVert_{B_{\infty,1}^{0}}
    +\lVert \nabla u^h\rVert_{B_{\infty,1}^{0}}\lVert \tau\rVert_{B_{\infty,1}^{0}}\\
  &\quad+\lVert \nabla u^l\rVert_{B_{\infty,1}^{2\beta-2}}\lVert \tau^l\rVert_{B_{\infty,1}^{1}}
    +\lVert \nabla u^h\rVert_{B_{\infty,1}^{2\beta-2}}\lVert \tau^l\rVert_{B_{\infty,1}^{1}}
    +\lVert \nabla u\rVert_{B_{\infty,1}^{2\beta-2}}\lVert \tau^h\rVert_{B_{\infty,1}^{1}}.
\end{align*}
Since $\beta<1$, straightforward computations give 
\begin{align*}
  \left\| \tau^l\right\|_{B_{\infty,1}^{0}}
  &=\sum_{j\geq-1}\left\| \Delta_j\tau^l\right\|_{L^\infty}
    \lesssim\left\| \tau^l\right\|_{L^\infty}
    \lesssim\int_{|\xi|\leq C_0}|\widehat{\tau^l}(\xi)|\,\mathrm{d}\xi\\
  &\lesssim\biggl(\int_{|\xi|\leq C_0}|\xi|^{-2\beta}\,\mathrm{d}\xi\biggr)^{1/2}
     \biggl(\int_{|\xi|\leq C_0}|\xi|^{2\beta}|\widehat{\tau^l}(\xi)|^2\,\mathrm{d}\xi\biggr)^{1/2}\\
  &\lesssim\left\| \Lambda^\beta\tau^l\right\|_{L^2},
\end{align*}
from which it follows that
\begin{align*}
J_1&\lesssim\lVert \nabla u^l\rVert_{L^2}\lVert \Lambda^\beta\tau^l\rVert_{L^2}
    +\lVert u\rVert_{B_{\infty,1}^{2\beta-1}}\lVert \tau\rVert_{B_{\infty,1}^{2\beta}}^{h}
    +\lVert \nabla u\rVert_{B_{\infty,1}^{0}}^{h}\lVert \tau\rVert_{B_{\infty,1}^{0}}\\
     &\quad+\lVert \nabla u^l\rVert_{L^2}\lVert \Lambda^{\beta}\tau^l\rVert_{L^2}
    +\lVert \nabla u\rVert_{B_{\infty,1}^{0}}^{h}\lVert \tau\rVert_{B_{\infty,1}^{0}}
    +\lVert u\rVert_{B_{\infty,1}^{2\beta-1}}\lVert \tau\rVert_{B_{\infty,1}^{2\beta}}^{h}\\
  &\lesssim\lVert \nabla u^l\rVert_{L^2}\lVert \Lambda^\beta\tau^l\rVert_{L^2}
    +\lVert \nabla u\rVert_{B_{\infty,1}^{0}}^{h}\lVert \tau\rVert_{B_{\infty,1}^{0}}
    +\lVert u\rVert_{B_{\infty,1}^{2\beta-1}}\lVert \tau\rVert_{B_{\infty,1}^{2\beta}}^{h}.
\end{align*}
By virtue of Lemma \ref{R_trans_cumm}, we obtain that 
\begin{align*}
    J_2 &\lesssim\left\| \nabla u\right\|_{L^\infty}\left\| \tau\right\|_{B_{\infty,1}^{0}}\\
    &\lesssim \lVert \nabla u^l\rVert_{L^\infty}\lVert \tau^l\rVert_{B_{\infty,1}^{0}}+\lVert \nabla u^l\rVert_{L^\infty}\lVert \tau^h\rVert_{B_{\infty,1}^{0}}+
    \lVert \nabla u^h\rVert_{L^\infty}\lVert \tau\rVert_{B_{\infty,1}^{0}}\\
    &\lesssim \lVert \nabla u^l\rVert_{L^2}\lVert \Lambda^\beta\tau^l\rVert_{L^2}
    +\lVert u\rVert_{B_{\infty,1}^{2\beta-1}}\lVert \tau\rVert_{B_{\infty,1}^{2\beta}}^{h}
    +\lVert \nabla u\rVert_{B_{\infty,1}^{0}}^{h}\lVert \tau\rVert_{B_{\infty,1}^{0}}.
\end{align*}
In a similar way, we infer from Lemma \ref{nega_cumm} that 
\begin{align*}
    J_3 \lesssim \lVert \nabla u\rVert_{L^\infty}\lVert \nabla u\rVert_{B_{\infty,1}^{2\beta-2}}
    \lesssim \|\nabla u^l\|_{L^2}^2+\|u\|_{B^{2\beta-1}_{\infty,1}}\|\nabla u\|^h_{B^0_{\infty,1}}.
\end{align*}
Since \(J_4=0\) for \(d=2\), it suffices to consider \(d=3\), for which \(\|u^l\|_{B_{\infty,1}^1}\lesssim\|\nabla u^l\|_{L^2}\) follows from the local integrability of \(|\xi|^{-2}\).
Using Bony's decomposition and Lemma \ref{Toperator}, we have
\begin{align*}
    \|T_{\omega}\nabla u\|_{B^{2\beta-2}_{\infty,1}}+\|T_{\nabla u}\omega\|_{B^{2\beta-2}_{\infty,1}} &\lesssim \|\omega\|_{L^{\infty}}\|\nabla u\|_{B^{2\beta-2}_{\infty,1}}+\|\nabla u\|_{L^{\infty}}\|\omega\|_{B^{2\beta-2}_{\infty,1}}.
    \end{align*}
 In view of $\mathrm{div}~\omega=0$ and Lemma \ref{Roperator}, the remainder term satisfies 
\begin{align*}
    \|R(\omega,\nabla u)\|_{B^{2\beta-2}_{\infty,1}} \lesssim \|R(\omega,u)\|_{B^{2\beta-1}_{\infty,1}}\lesssim\|\omega\|_{B^0_{\infty,1}}\|u\|_{B^{2\beta-1}_{\infty,1}}.
\end{align*}
Hence, we deduce that
\begin{align*}
    |J_4|&\lesssim \|u\|_{B^{2\beta-1}_{\infty,1}} \|u\|_{B^{1}_{\infty,1}} \\
    &\lesssim \|u^l\|_{B^{2\beta-1}_{\infty,1}}\|u^l\|_{B^{1}_{\infty,1}}+\|u^h\|_{B^{2\beta-1}_{\infty,1}}\|u^l\|_{B^{1}_{\infty,1}}+\|u\|_{B^{2\beta-1}_{\infty,1}}\|u^h\|_{B^{1}_{\infty,1}}
    \\
    &\lesssim\|\nabla u^l\|_{L^2}^2+\|u\|^h_{B^{1}_{\infty,1}}\|u\|_{L^2}+\|u\|_{B^{2\beta-1}_{\infty,1}}\|u\|^h_{B^{1}_{\infty,1}}.
\end{align*}
Substituting the estimates for $J_1-J_4$ into (\ref{gamma_h}), we conclude that 
\begin{align}\label{gamma_hh}
   \frac{{d}}{{d}t}\lVert \Gamma_{\beta}\rVert_{B_{\infty,1}^{0}}^{h}+\frac12\lVert \Gamma_{\beta}\rVert_{B_{\infty,1}^{2-2\beta}}^{h}
  &\lesssim a\lVert \tau\rVert_{B_{\infty,1}^{0}}^{h}+\lVert \Lambda^{2-2\beta}\tau\rVert_{B_{\infty,1}^{0}}^{h}
  +D_l^2+\left(E_l+E_h\right)D_h.
\end{align}
Next, we estimate $\tau$. According to \(\eqref{eq0}_{2}\) and Lemma \ref{cumm_trans}, we deduce that
\begin{align}\label{tau_h}
  &\quad \frac{{d}}{{d}t}\lVert \tau\rVert_{B_{\infty,1}^{0}}^{h}
      +\lVert \tau\rVert_{B_{\infty,1}^{2\beta}}^{h}+a\lVert \tau\rVert_{B_{\infty,1}^{0}}^{h}\\
  &\lesssim\lVert D(u)\rVert_{B_{\infty,1}^{0}}^{h}+\lVert Q(\nabla u,\tau)\rVert_{B_{\infty,1}^{0}}^{h}
     +\sum_{j\geq0}\lVert [u\cdot\nabla,\Delta_j]\tau\rVert_{L^\infty}\notag\\
  &\lesssim\lVert \nabla u\rVert_{B_{\infty,1}^{0}}^{h}+\lVert \nabla u^l\rVert_{L^2}\lVert \Lambda^\beta\tau\rVert_{L^2}
  +\bigl(\lVert u\rVert_{B_{\infty,1}^{2\beta-1}}+\lVert \tau\rVert_{B_{\infty,1}^{0}}\bigr)
     \bigl(\lVert \nabla u\rVert_{B_{\infty,1}^{0}}^{h}+\lVert \tau\rVert_{B_{\infty,1}^{2\beta}}^{h}\bigr)\notag.
\end{align}
Since $\beta>0$ and $2-2\beta<2\beta$, for a  sufficiently small constant $\theta>0$ and a fixed $j_0$ large enough, we have
\begin{align}\label{linear_absorb}
  a\lVert \tau\rVert_{B_{\infty,1}^{0}}^{h}+
    \lVert \Lambda^{2-2\beta}\tau\rVert_{B_{\infty,1}^{0}}^{h}\le \frac{\theta}{2}\lVert \tau\rVert_{B_{\infty,1}^{2\beta}}^{h}.
\end{align}
Hence, (\ref{gamma_hh})+$\theta$(\ref{tau_h}) leads to
\begin{align}\label{gamma_tau}
  &\quad \frac{{d}}{{d}t}\bigl(\lVert \Gamma_{\beta}\rVert_{B_{\infty,1}^{0}}^{h}+\theta\lVert \tau\rVert_{B_{\infty,1}^{0}}^{h}\bigr)
    +\frac12\lVert \Gamma_{\beta}\rVert_{B_{\infty,1}^{2-2\beta}}^{h}+\theta\lVert \tau\rVert_{B_{\infty,1}^{2\beta}}^{h}
    +a\theta\lVert \tau\rVert_{B_{\infty,1}^{0}}^{h}
    \\ \notag
  &\lesssim a\lVert \tau\rVert_{B_{\infty,1}^{0}}^{h}+\lVert \Lambda^{2-2\beta}\tau\rVert_{B_{\infty,1}^{0}}^{h}
    +\theta\lVert \nabla u\rVert_{B_{\infty,1}^{0}}^{h}+D_l^2+(E_l+E_h)D_h 
    \\ \notag
    &\lesssim \theta\lVert \nabla u\rVert_{B_{\infty,1}^{0}}^{h}+D_l^2+(E_l+E_h)D_h. \notag
\end{align}
 Noting that $\lVert u\rVert_{B_{\infty,1}^{2\beta-1}}^{h}\lesssim\lVert \Gamma_{\beta}\rVert_{B_{\infty,1}^{0}}^{h}+\lVert \tau\rVert_{B_{\infty,1}^{0}}^{h}$, we deduce that
\begin{align}\label{boot_h}
  \frac{{d}}{{d}t}E_h+D_h
   &\le \tilde C\left( D_l^2+(E_l+E_h)D_h\right).
\end{align}
Choosing $c_0$ such that $c_0 \tilde C <1$, we then infer from $(\ref{boot_l})+c_0(\ref{boot_h})$ that
\begin{align*}
    \frac{d}{dt} \left(E_l^2+E_h\right)+D_l^2+D_h \lesssim 
    E_l D_l^2+E_l^2D_h+ \left(E_l+E_h\right)D_h.
\end{align*}
Under the bootstrap assumption, choosing $\delta$ sufficiently small yields 
\[
\frac{d}{dt} \left(E_l^2+E_h\right)+D_l^2+D_h \lesssim 0.
\]
Integrating over $[0,T]$ and choosing $\epsilon$ sufficiently small, we obtain
\[
  \sup_{t\in [0,T]}(E_l^2+E_h)+\int_0^T \left(D_l^2+D_h\right)dt\leq\frac \delta2.
\]
 We thus complete the proof by a standard bootstrap argument.
\end{proof}

\section{Uniqueness for $\frac{1}{2}<\beta<1$}
We now prove the uniqueness of the solution. We point out that the uniqueness does not depend on the smallness of the $L^2$ energy.
\begin{viscblock}
Assume $(u_1,\tau_1)$ and $(u_2,\tau_2)$ are two solutions of (\ref{eq0}) with the same initial data. Then $v\triangleq u_1-u_2$ and $\sigma \triangleq \tau_1-\tau_2$ satisfy the following equations 
\[
  \left\{
    \begin{aligned}
      & \partial_t v+\mathbb{P}(u_1\cdot\nabla v)=\mathbb{P}\operatorname{div}\sigma-\mathbb{P}(v\cdot\nabla u_2),\\
      & \partial_t\sigma+u_1\cdot\nabla\sigma+a\sigma+\Lambda^{2\beta}\sigma=D(v)-v\cdot\nabla\tau_2-Q(\nabla u_2,\sigma)-Q(\nabla v,\tau_1),\\
      & \left.v\right|_{t=0}=0,\quad \left.\sigma\right|_{t=0}=0.
    \end{aligned}
  \right.
\]
The $L^2$ inner product gives us that
\begin{align}\label{E_diff}
  &\quad \frac12\frac{{d}}{{d}t}\bigl(\lVert v\rVert_{L^2}^{2}+\lVert \sigma\rVert_{L^2}^{2}\bigr)
      +a\lVert \sigma\rVert_{L^2}^{2}+\lVert \Lambda^\beta\sigma\rVert_{L^2}^{2} \\
  &=-\langle \mathbb{P}(v\cdot\nabla u_2),v\rangle-\langle v\cdot\nabla\tau_2,\sigma\rangle
     -\langle Q(\nabla u_2,\sigma),\sigma\rangle-\langle Q(\nabla v,\tau_1),\sigma\rangle. \notag
\end{align}
To recover the dissipation of $v$, we introduce $K\triangleq(I-\Delta)^{-\beta}\mathbb{P}\operatorname{div}$ and consider the following cross-energy estimate.  We then obtain
\begin{align}\label{cross_diff}
  &\quad \frac{{d}}{{d}t}\langle v,K\sigma\rangle+\frac12\lVert \nabla v\rVert_{H^{-\beta}}^{2} \\
  &=\langle \mathbb{P}\operatorname{div}\sigma,K\sigma\rangle-\langle K\Lambda^{2\beta}\sigma,v\rangle-a\langle K\sigma,v\rangle \notag\\ 
  &\quad-\langle \mathbb{P}(u_1\cdot\nabla v),K\sigma\rangle-\langle K(u_1\cdot\nabla\sigma),v\rangle
    +\langle F,K\sigma\rangle+\langle KG,v\rangle, \notag
\end{align}
where \begin{align*}
  F\triangleq-\mathbb{P}(v\cdot\nabla u_2)\quad \quad and \quad \quad
  G\triangleq-v\cdot\nabla\tau_2-Q(\nabla u_2,\sigma)-Q(\nabla v,\tau_1).
\end{align*}
Let $k>0$ be a sufficiently small constant to be determined later. It is not difficult to check that $\mathcal E\triangleq\lVert v\rVert_{L^2}^{2}+\lVert \sigma\rVert_{L^2}^{2}+2k\langle v,K\sigma\rangle\sim\lVert v\rVert_{L^2}^{2}+\lVert \sigma\rVert_{L^2}^{2}$. Hence, combining (\ref{E_diff}) and (\ref{cross_diff}) we get that
\begin{align*}
  &\quad \frac12\frac{{d}}{{d}t}\mathcal E
  +a\lVert \sigma\rVert_{L^2}^{2}
  +\lVert \Lambda^\beta\sigma\rVert_{L^2}^{2}
  +\frac{k}{2}\lVert \nabla v\rVert_{H^{-\beta}}^{2} \\
  &=\underbrace{
      k\bigl(
        \langle \mathbb{P}\operatorname{div}\sigma,K\sigma\rangle
        -\langle K\Lambda^{2\beta}\sigma,v\rangle
        -a\langle K\sigma,v\rangle
      \bigr)
    }_{\mathcal{L}} 
  +\underbrace{
      \langle F,v\rangle+\langle G,\sigma\rangle
    }_{\mathcal{NL}_1} \\
  &\quad\underbrace{
      -k\langle \mathbb{P}(u_1\cdot\nabla v),K\sigma\rangle
      -k\langle K(u_1\cdot\nabla\sigma),v\rangle
    }_{\mathcal{NL}_2} 
  +\underbrace{
      k\langle F,K\sigma\rangle+k\langle KG,v\rangle
    }_{\mathcal{NL}_3}.
\end{align*}
\textbf{Linear term.}
\\
Using H\"older's and Young's inequalities, it is not difficult to check that
\begin{align*}
|\mathcal{L}|\le \frac{k}{4}\lVert \nabla v\rVert_{H^{-\beta}}^{2}+kC\lVert \Lambda^\beta\sigma\rVert_{L^2}^{2}+2ka^2\|\sigma\|_{L^2}^2.
\end{align*}
\textbf{Nonlinear terms.}
\\
We first estimate $\mathcal{NL}_1$. 
The most difficult term in $\mathcal{NL}_1$ is $\langle Q(\nabla v,\tau_1),\sigma\rangle$.
According to Lemma \ref{frac_laibunizi} and Young's inequality, we have
\begin{align*}
    |\langle Q(\nabla v,\tau_1),\sigma\rangle| &\lesssim \|\nabla v\|_{H^{-\beta}}\left( \|\tau_1\|_{L^{\infty}}\|\sigma\|_{H^{\beta}}+\|\tau_1\|_{B^{\beta}_{\infty,1}}\|\sigma\|_{L^2}\right)\\
    &\lesssim \|\nabla v\|_{H^{-\beta}}\left(\|\tau_1\|_{L^{\infty}}\|\Lambda^{\beta}\sigma\|_{L^2}+\|\tau_1\|_{B^{\beta}_{\infty,1}}\|\sigma\|_{L^2} \right)\\
    &\leq C\epsilon\lVert \nabla v\rVert_{H^{-\beta}}\lVert \Lambda^\beta\sigma\rVert_{L^2}
     +C\lVert \sigma\rVert_{L^2}^{2}\lVert \tau_1\rVert_{B_{\infty,1}^{\beta}}^{2}+\frac{k}{16}\lVert \nabla v\rVert_{H^{-\beta}}^{2} \\
  &\leq C\epsilon\lVert \nabla v\rVert_{H^{-\beta}}\lVert \Lambda^\beta\sigma\rVert_{L^2}
     +\frac{k}{16}\lVert \nabla v\rVert_{H^{-\beta}}^{2}
  +C\lVert \sigma\rVert_{L^2}^{2} \|\tau_1\|_{B^0_{\infty,1}}\bigl(\lVert \tau_1\rVert_{L^2}+\lVert \tau_1\rVert_{B_{\infty,1}^{2\beta}}^h\bigr).
\end{align*}
Here we used $ \|\sigma\|_{H^{\beta}}\lesssim\|\sigma\|_{L^2}+\|\Lambda^{\beta}\sigma\|_{L^2}$ and $\|\tau_1\|_{B^{\beta}_{\infty,1}}^2\lesssim\|\tau_1\|_{B^{0}_{\infty,1}}\|\tau_1\|_{B^{2\beta}_{\infty,1}}$.
Applying H\"older's inequality to the remaining terms yields
\begin{align*}
|\mathcal{NL}_1|\le& C \|\nabla (u_2,\tau_2)\|_{L^{\infty}} \left(\|v\|_{L^2}^2+\|\sigma\|_{L^2}^2\right)+C\epsilon\lVert \nabla v\rVert_{H^{-\beta}}\lVert \Lambda^\beta\sigma\rVert_{L^2}\\
     &+\frac{k}{16}\lVert \nabla v\rVert_{H^{-\beta}}^{2}
  +C\lVert \sigma\rVert_{L^2}^{2}\|\tau_1\|_{B^0_{\infty,1}}\bigl(\lVert \tau_1\rVert_{L^2}+\lVert \tau_1\rVert_{B_{\infty,1}^{2\beta}}^h\bigr).
\end{align*}
According to Lemma \ref{K_cumm}, we obtain that
\begin{align*}
  |\mathcal{NL}_2|
  = k|\langle [u_1\cdot\nabla,K]\sigma,v\rangle|
  \lesssim\lVert \nabla u_1\rVert_{L^\infty}\lVert \sigma\rVert_{L^2}\lVert v\rVert_{L^2}.
\end{align*}
Finally, we have
\begin{align*}
    |\mathcal{NL}_3|
    &\lesssim |\langle F,K\sigma\rangle|+|\langle G,(I-\Delta)^{-\beta}\mathbb{P} \nabla v\rangle|.
\end{align*}
It is not difficult to check that
\[
\|K \sigma\|_{L^2}\lesssim\|\sigma\|_{L^2}~,~~ \|(I-\Delta)^{-\beta}\mathbb{P} \nabla v\|_{L^2}\lesssim\|v\|_{L^2}~ \text{and} \quad\|(I-\Delta)^{-\beta}\mathbb{P} \nabla v\|_{H^{\beta}}\lesssim\|\nabla v\|_{H^{-\beta}}.
\]
Hence, the estimate for $\mathcal{NL}_3$ is the same as that for $\mathcal{NL}_1$.\\
Combining the estimates for the linear and nonlinear terms yields
\begin{align*}
    &\quad \frac{1}{2}\frac{d}{dt}\|(v,\sigma)\|_{L^2}^2+a\|\sigma\|_{L^2}^2+\|\Lambda^{\beta}\sigma\|_{L^2}^2+\frac{k}{2}\|\nabla v\|_{H^{-\beta}}^2\\
    &\lesssim \|(v,\sigma)\|_{L^2}^2\left( \sum_{i=1,2}\|\nabla(u_i,\tau_i)\|_{L^{\infty}}+\|\tau_1\|_{B^0_{\infty,1}}\|\tau_1\|_{L^2}+\|\tau_1\|_{B^0_{\infty,1}}\|\tau_1\|_{B^{2\beta}_{\infty,1}}^h \right).
\end{align*}
Gronwall's inequality then implies 
\[
\sup_{t\in[0,T]} \|(v,\sigma)\|_{L^2}^2 \lesssim \|(v,\sigma)(0)\|_{L^2}^2.
\]
The uniqueness then follows since $\|(v,\sigma)(0)\|_{L^2}=0$.
\end{viscblock}

\section{Global regularity for $\beta=1$}
Now we consider the case of $\beta=1,~d=2,3$. We first note that the closure of $L^2$ energy and uniqueness remain valid for $\beta=1$. The only thing to note is that the estimate for $I_4$ is now
\[
|I_4|\lesssim|\langle (u \cdot \nabla \tau)^l, \nabla u^l\rangle|\lesssim \|u\|_{L^2}\|\nabla \tau\|_{L^2}\|\nabla u^l\|_{L^2}.
\]Therefore, owing to a similar bootstrap argument, we just need to close the Besov energy. We recall that in this case 
\begin{align*}
&E_l = \| (u, \tau) \|_{L^2}, & D_l^2 &= \| \nabla u^l \|_{L^2}^2 + \| \nabla \tau \|_{L^2}^2 + a \| \tau \|_{L^2}^2, \\
&E_h = \| u \|_{B^1_{\infty, 1}}^h + \| \tau \|_{B^0_{\infty, 1}}^h, & D_h &= \| u \|_{B^1_{\infty, 1}}^h + \| \tau \|_{B^2_{\infty, 1}}^h.
\end{align*}
We then obtain from $\Gamma=\omega-\mathcal{R}\tau$ that
\begin{align}\label{eq_localgamma}
(\partial_t + u \cdot \nabla)\Delta_j \Gamma  + \frac{1}{2}\Delta_j \Gamma = &(a - \frac{1}{2})\Delta_j\mathcal{R} \tau + \Delta_j\mathcal{R} Q(\nabla u,\tau) 
 + [\mathcal{R}\Delta_j, u \cdot \nabla]\tau \\
 &+ [u \cdot \nabla, \Delta_j]\omega
 +\mathbf{1}_{d=3} \Delta_j\left(\omega\cdot \nabla u \right)
 \triangleq F_j. \notag
\end{align}
Since $\|\tau^l\|_{B^0_{\infty,1}}\lesssim \|\Lambda^{\beta}\tau^l\|_{L^2}$ is not available for $(\beta,d)=(1,2)$\footnote{Indeed, for $(\beta,d)=(1,3)$ the inequality remains valid, so in this case we can still use the previous estimates.}, we estimate $\|\Delta_j \mathcal{R}Q\|_{L^{\infty}}$ directly rather than using Lemma \ref{Toperator} and Lemma \ref{Roperator}. For each product $\tau_{mn} \partial_k u_i$ in $Q$, we write
\[\Delta_j(\tau_{mn} \partial_k u_i) = \tau_{mn} \partial_k \Delta_j u_i + [\Delta_j, \tau_{mn}] \partial_k u_i.\]
By virtue of Lemma \ref{paicu}, we derive that
\begin{align*}
   \|[\Delta_j, \tau_{mn}] \partial_k u_i\|_{L^{\infty}} &\lesssim 2^{-j} \|\nabla \tau\|_{L^{\infty}} \|\nabla u\|_{L^{\infty}}\\
&\lesssim 2^{-j}\left(\|\nabla u^l\|_{L^{\infty}} \|\nabla\tau^l\|_{L^{\infty}}+\|\nabla u^h\|_{L^{\infty}}\|\nabla\tau^l\|_{L^{\infty}}+\|\nabla u\|_{L^{\infty}}\|\nabla\tau^h\|_{L^{\infty}}\right)\\
&\lesssim 2^{-j} \left(\|\nabla u^l\|_{L^2}\|\nabla \tau\|_{L^2}+\|\nabla u^h\|_{L^{\infty}}\|\tau\|_{L^2}+\|\nabla u\|_{L^{\infty}}\|\nabla\tau^h\|_{L^{\infty}}\right).
\end{align*}
It follows that
\begin{align}\label{gamma1}
    \| \mathcal{R}Q\|_{B^0_{\infty,1}}^h \lesssim \| Q\|_{B^0_{\infty,1}}^h &\lesssim \sum_{j\ge j_0-1}\sum_{m,n,k,i} \|\Delta_j(\tau_{mn} \partial_k u_i)\|_{L^{\infty}}
    \\ \notag
    &\lesssim \|\tau\|_{L^{\infty}}\|u\|^h_{B^1_{\infty,1}}+\sum_{j\ge j_0-1}\sum_{m,n,k,i}\|[\Delta_j, \tau_{mn}] \partial_k u_i\|_{L^{\infty}}
    \\\notag
   & \lesssim D_l^2+(E_l+E_h)D_h.
\end{align}
Lemma \ref{paicu} and Lemma \ref{cumm_trans} also give us that 
\begin{align}\label{gamma2}
   \sum_{j\ge j_0-1} \left(\left\|[\mathcal{R}\Delta_j, u \cdot \nabla]\tau\right\|_{L^{\infty}} + \left\|[u \cdot \nabla, \Delta_j]\omega\right\|_{L^{\infty}} \right)
   &\lesssim \|\nabla u\|_{L^{\infty}}\left(\sum_{j\ge j_0-1}2^{-j}\|\nabla\tau\|_{L^{\infty}}+\|\omega              \|_{B^0_{\infty,1}}\right)
   \\\notag
    &\lesssim D_l^2+(E_l+E_h)D_h,
\end{align}
where we used $\|\omega\|_{B^0_{\infty,1}}
\lesssim\|\nabla u^l\|_{L^2}+\|u\|_{B^1_{\infty,1}}^h$. By the estimate for $J_4$ with $\beta=1$, we obtain
\begin{align}\label{gamma3}
    \|\mathbf{1}_{\{d=3\}} (\omega\cdot\nabla u)\|^h_{B^{0}_{\infty,1}} \lesssim\|u\|_{B^1_{\infty,1}}^2\lesssim D_l^2+(E_l+E_h)D_h.
\end{align}
The transport estimate for (\ref{eq_localgamma}) tells us that
\begin{align*}  
\|\Delta_j\Gamma(t)\|_{L^{\infty}}
\le e^{-t/2}\|\Delta_j\Gamma(0)\|_{L^{\infty}}
+\int_0^t e^{-(t-s)/2}\|F_j(s)\|_{L^{\infty}} \ ds ,
\end{align*}
which implies 
\begin{align*} \sup_{t\in[0,T]}\|\Delta_j\Gamma(t)\|_{L^{\infty}} \le \|\Delta_j\Gamma(0)\|_{L^{\infty}}+\int_0^T\|F_j(s)\|_{L^{\infty}} \ ds,
\end{align*}
and 
\begin{align*}
\int_0^T\|\Delta_j\Gamma(t)\|_{L^{\infty}}\,dt
&\le 2\|\Delta_j\Gamma(0)\|_{L^{\infty}}
+\int_0^T\|F_j(s)\|_{L^{\infty}}
\underbrace{\int_s^T e^{-(t-s)/2}\,dt}_{\le 2}\,ds .
\end{align*}
Adding the two estimates above, we infer from (\ref{gamma1}), (\ref{gamma2}) and (\ref{gamma3}) that 
\begin{align*}
&\quad \sup_{t \in[0,T]}\|\Gamma(t)\|^h_{B^0_{\infty,1}}
+\int_0^T\|\Gamma(t)\|^h_{B^0_{\infty,1}}\,dt\\
&\le C\|\Gamma(0)\|^h_{B^0_{\infty,1}}
+C \int_0^T\sum_{j\ge j_0-1}\|(a-\frac12)\mathcal R\Delta_j\tau\|_{L^{\infty}} dt+C \int_0^T \left( D_l^2+(E_l+E_h)D_h\right)dt
\\
&\le C\|\Gamma(0)\|^h_{B^0_{\infty,1}}+C 2^{-2j_0} \int_0^T \|\tau\|_{B^2_{\infty,1}}^h dt+C \int_0^T \left( D_l^2+(E_l+E_h)D_h\right)dt.
\end{align*}
Applying a similar procedure to $\tau$, we obtain 
\begin{align*}
&\quad \sup_{[0,T]} \|\tau\|_{B^0_{\infty,1}}^h + \int_0^T \|\tau\|_{B^2_{\infty,1}}^h dt \\
&\le C\|\tau_0\|_{B^0_{\infty,1}}^h + C \int_0^T \|u\|_{B^1_{\infty,1}}^h dt + C \int_0^T \left( D_l^2 + (E_l + E_h) D_h \right) dt.
\end{align*}
We multiply the stress estimate
by a sufficiently small constant $\theta>0$ and add it to the estimate for $\Gamma$. Taking $j_0$ sufficiently large then gives
 \begin{align*}
 \sup_{t\in[0,T]}E_h+\int_0^T D_h
    &\le CE_h(0)+ C \int_0^T \left( D_l^2 + (E_l + E_h) D_h \right) dt.
\end{align*}
We thus complete the proof for $\beta=1$.

\smallskip
\noindent\textbf{Acknowledgments.}
This work was partially supported by the National Natural Science Foundation of
  China (No.12571261).

\vspace{2mm}

\noindent\textbf{Conflict of interest.} The authors do not have any possible conflicts of interest.

\vspace{2mm}

\noindent\textbf{Data availability statement.}
 Data sharing is not applicable to this article, as no data sets were generated or analyzed during the current study.
\bibliographystyle{abbrv}
\bibliography{Oldroyd-Bref}
\end{document}